\documentclass[10pt,a4paper,reqno]{amsart}
\usepackage[utf8]{inputenc}
\usepackage[english]{babel}
\usepackage{color}
\usepackage[colorlinks,linkcolor=blue,citecolor=red]{hyperref}
\usepackage{amssymb}
\usepackage{amsmath}
\usepackage{lmodern}
\usepackage[IL2]{fontenc}
\usepackage{url}
\usepackage{graphicx}
\usepackage{standalone}

\usepackage{pgf,tikz}
\usepackage{mathrsfs}
\usetikzlibrary{arrows}
\usetikzlibrary{calc}
\usetikzlibrary{patterns}
\usepackage{tkz-fct}

\newtheorem{defi}{\bf D\scriptsize EFINITION \normalsize}
\newtheorem{theorem}{\bf T\scriptsize HEOREM \normalsize}
\newtheorem{lm}{\bf L\scriptsize EMMA \normalsize}
\newtheorem{dk}{\bf C\scriptsize OROLLARY \normalsize}
\newtheorem{rem}{\bf R\scriptsize EMARK \normalsize}
\newtheorem{exa}{\bf E\scriptsize XAMPLE \normalsize}
\newtheorem{pro}{\bf P\scriptsize ROBLEM \normalsize}
\newtheorem{prop}{\bf P\scriptsize ROPOSITION \normalsize}
\newtheorem{no}{\bf N\scriptsize OTE \normalsize}

\newtheorem{conj}{\bf C\scriptsize ONJECTURE \normalsize}
\newtheorem{hypo}{\bf H\scriptsize YPOTHESIS \normalsize}

\def\kopr{\hfill\raisebox{3pt}{\framebox{$\star$}}}
\newenvironment{example}{\begin{exa}\rm}{$\kopr$\end{exa}}
\newenvironment{remark}{\begin{rem}\rm}{$\kopr$\end{rem}}
\newenvironment{definition}{\begin{defi}\rm}{\end{defi}}

\newenvironment{lemma}{\begin{lm}\it}{\end{lm}}
\newenvironment{corollary}{\begin{dk}\it}{\end{dk}}
\newenvironment{proposition}{\begin{prop}\it}{\end{prop}}

\newcommand{\nadsebou}[2]{\begin{array}{c} #1 \\ #2 \end{array}}

\newcommand{\zav}[1]{\left( #1 \right)}
\newcommand{\szav}[1]{\left\{ #1 \right\}}

\newcommand{\imag}{{\rm i}}

\renewcommand\Re{\operatorname{Re}}
\renewcommand\Im{\operatorname{Im}}

\newcommand{\C}{{\mathbb{C}}}

\newcommand{\tr}{{\rm tr}\,}

\allowdisplaybreaks
\begin{document}
\title[Cuspic representation and attainment]{Cuspic representation of class-three curves and the attainment problem for numerical ranges}
 \author{Petr Blaschke}
 \address{ Mathematical Institute, Silesian University in Opava, Na Rybnicku 1, 746 01 Opava, Czech Republic}

\email{Petr.Blaschke@math.slu.cz}

\begin{abstract}The attainment problem asks which closed and bounded subsets of the complex plane can be realized as numerical ranges of finite matrices. In this paper, we provide a complete solution to this problem for $3\times3$ matrices. Our approach is based on the study of algebraic curves of class three arising as Kippenhahn curves. We introduce a new representation of these curves, called the cuspic representation, which allows us to formulate necessary and sufficient conditions for attainability in simple geometric terms. Moreover, we explicitly construct a matrix attaining any admissible curve and provide a geometric characterization of the flat portions of its numerical range.
\end{abstract}
\maketitle

\section{Introduction} 
For a matrix $A\in\mathbb C^{n\times n}$ the numerical range is defined by $$ W(A)=\{x^\star A x;\;x^\star x=1\}. $$ According to the Toeplitz-Hausdorff theorem, $W(A)$ is a compact convex subset of the complex plane. 

The inverse question: 
\begin{quote} 
\textit{Which compact convex sets arise as numerical ranges of finite matrices? }
\end{quote} 
is usually referred to as the \textit{attainment problem}. General algebraic criteria for attainment follow from the theory of hyperbolic polynomials and the Helton--Vinnikov theorem \cite{HeltonVinnikov}. In dimension three the possible numerical ranges have also been studied in detail in \cite{RodmanSpitkovsky}. Our aim here is not to replace these results, but to give an alternative geometric criterion. 

A classical result of Kippenhahn \cite{Kippenhahn} associates to every matrix $A\in\mathbb C^{n\times n}$ a real algebraic curve $C(A)$, called the Kippenhahn curve, whose convex hull coincides with the numerical range: $ W(A)={\rm ch}(C(A))$.  This suggests the following closely related problem in algebraic geometry: 
\begin{quote} 
\textit{Which algebraic curves occur as Kippenhahn curves? }
\end{quote} 
In dimension three, if the defining determinant is irreducible, the curve $C(A)$ has class three and degree at most six. For instance, consider the matrix
\begin{align}\label{CAex}
A_0:=\left[\begin{array}{ccc}
-\frac{4}{3}-\frac{11 \,\imag}{9} & \frac{1}{3}-\frac{2 \,\imag}{9} & \frac{4 \,\imag}{9} 
\\
 \frac{1}{3}-\frac{2 \,\imag}{9} & \frac{13 \,\imag}{9} & -\frac{1}{3}-\frac{2 \,\imag}{9} 
\\
 \frac{4 \,\imag}{9} & -\frac{1}{3}-\frac{2 \,\imag}{9} & \frac{4}{3}-\frac{11 \,\imag}{9} 
\end{array}\right].
\end{align}
It can be shown that the corresponding Kippenhahn curve $C(A_0)$ satisfies the following degree 6 equation:
\begin{align*}
&1024 x^{6}+9216 x^{4} y^{2}-1728 x^{2} y^{4}+864 y^{6}+24576 x^{4} y +6912 x^{2} y^{3}
-1728 y^{5}+11264 x^{4}+14208 x^{2} y^{2}\\
&-2016 y^{4}-17664 x^{2} y +6016 y^{3}-18112 x^{2}-1632 y^{2}-3264 y +1760=0.
\end{align*}
This algebraic description is not particularly revealing and there is no clear condition on coefficients that would separate Kippenhahn curves from the remaining class-three curves. There is an alternative, though. 
 In a recent paper \cite{Blaschkecoval} we showed that every $3\times3$ Kippenhahn curve $C(A)$ admits a \textit{coval representation:} 
\begin{align}\label{eq1}
p(\lambda_1)p(\lambda_2)p(\lambda_3) = \frac{t_1}{4}\,p(\sigma), 
\end{align}
where $\lambda_j$ are the eigenvalues of $A$ and $\sigma$ is its secondary value. 

\begin{figure}[htbp] 
\centering %left bottom right top
\includegraphics[scale=0.5,trim=0cm 0.0cm 0cm 0cm,clip]{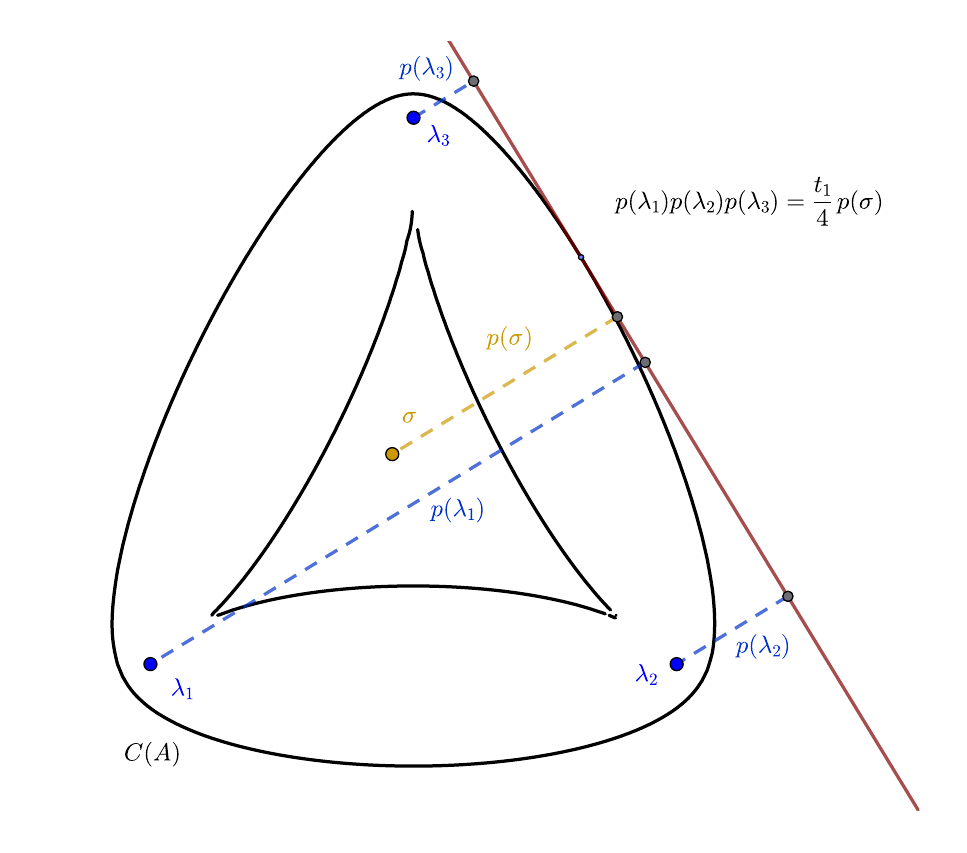}
\caption{Coval representation of Kippenhahn curve $C(A_0)$, where $A_0$ is given by (\ref{CAex}).
}\label{3x3ex1}

\end{figure}

Here, the quantity $p(a)$ measures the signed distance of $a$ to the tangent of our curve. In words, the equation (\ref{eq1}) says that the product of signed distances from eigenvalues to any tangent is proportional to the signed distance from the secondary value. The situation is depicted in Figure~\ref{3x3ex1}.
Although this representation contains substantial geometric information, it does not immediately lead to a geometric criterion for attainment. The purpose of the present paper is to introduce a different set of distinguished poles. Instead of eigenvalues we use three special points $\xi_1,\xi_2,\xi_3$ of the curve which we call ``triple points'' (generically these are cusps of the curve) and the common intersection $\chi$ of the corresponding tangent lines. 

\begin{figure}[htbp] 
\centering %left bottom right top
\includegraphics[scale=0.5,trim=0cm 0.0cm 0cm 0cm,clip]{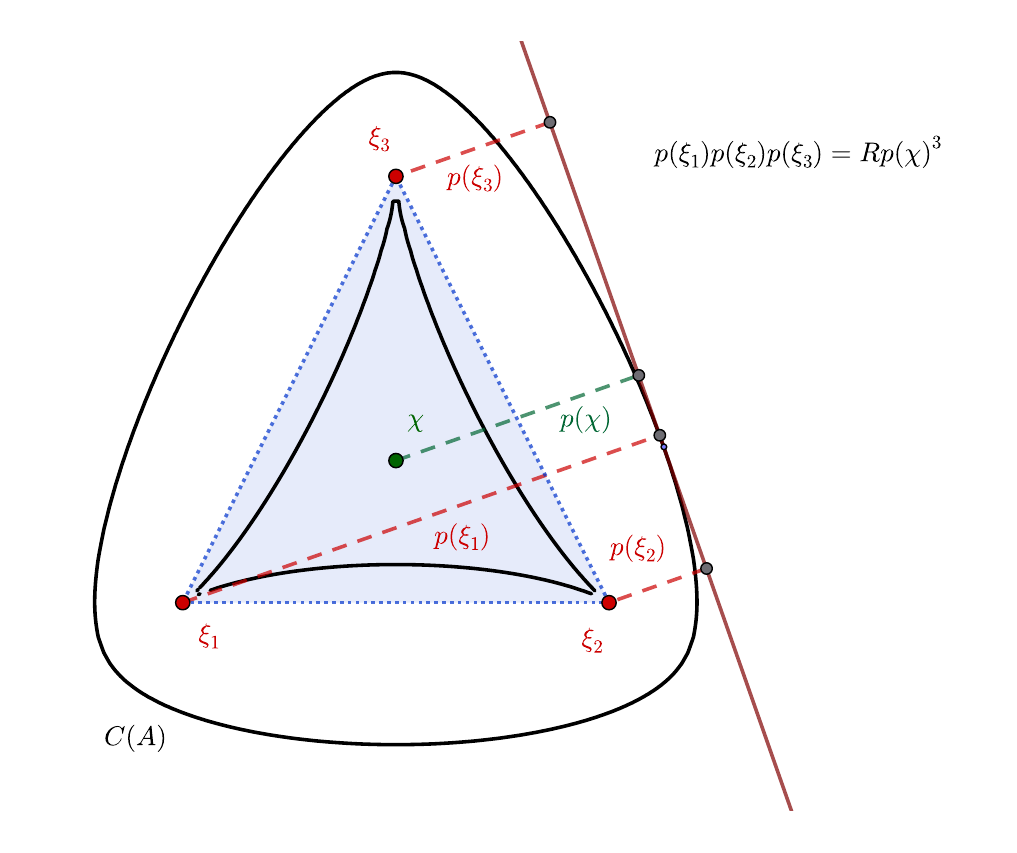}
\caption{Coval representation of the Kippenhahn curve $C(A_0)$, where $A_0$ is given by (\ref{CAex}) with cusps as primary poles. Triangle $\operatorname{ch}\szav{\xi_1,\xi_2,\xi_3}$ is highlighted.
}
\label{3x3excusp2}
\end{figure}

With these poles in hand we will show that every irreducible real algebraic class-three curve admits a unique representation in the form 
\begin{align}
p(\xi_1)p(\xi_2)p(\xi_3) = R p(\chi)^3. 
\end{align}
We call this the cuspic representation. The cuspic representation is unique up to a permutation of the primary poles and, in the case of infinite poles, the choice of signs of their normalized representatives. For the curve $C(A_0)$, for example, the new poles are $-1-\imag$, $1-\imag$ and $\imag$, with $\chi=-\imag/3$ and $R=1/2$. See Figure~\ref{3x3excusp2} for illustration and Theorem~\ref{uniquecuspictheorem} for the precise formulation of this result. 

The representation turns out to encode precisely the information needed for the attainment problem.
\begin{theorem}\label{mainth}
Let $\gamma$ be an irreducible real class-three algebraic curve that satisfies
$$
p(\xi_1)p(\xi_2)p(\xi_3)=Rp(\chi)^3.
$$
Then $\gamma=C(A)$ for some $A\in\C^{3\times3}$ if and only if all four poles $\xi_1,\xi_2,\xi_3,\chi$ are finite and
$$
 \chi\in\operatorname{ch}\szav{\xi_1,\xi_2,\xi_3},\qquad 0<R<1.
$$
Moreover, a nontrivial segment $[\xi_j,\xi_k]$ is a flat part of $\partial W(A)$ if and only if $\chi\in(\xi_j,\xi_k)$; every flat part is of this form.
\end{theorem}
The proof is constructive. For admissible data we provide an explicit matrix construction in Section~\ref{sec:attainment}.

\section{Copolar coordinates and covals} 
We briefly recall the notions from the theory of covals that will be needed later. A systematic treatment together with further examples can be found in \cite{Blaschkecoval}.
Throughout the paper all curves are assumed to be sufficiently smooth (at least piecewise) unless stated otherwise. 
\subsection{Copolar coordinates} 
\begin{definition} 
Let 
$$ \gamma:s\mapsto x(s)+\imag y(s) $$ 
be a planar curve parameterized by arc-length, that is 
$$ {x'}^2+{y'}^2=1. $$ 
We define the following quantities
\begin{align} 
p &:=-yx'+xy', & \text{pedal coordinate,}\\ 
p_c&:=xx'+yy', & \text{contrapedal coordinate,}\\ 
(x',y')&=(\cos\theta,\sin\theta), & \text{tangential angle,}\\ 
\kappa&:=-y'x''+x'y'', & \text{curvature,}\\ 
\rho&:=\frac1\kappa\quad(\kappa\ne0), & \text{radius of curvature}. 
\end{align} 
\end{definition} 
\begin{remark} 
Geometrically, $|p|$ is the distance from the origin to the tangent line, while $|p_c|$ is the distance from the origin to the normal line. The pair $(p,\theta)$ may be viewed as a dual counterpart of the ordinary polar coordinates $(r,\varphi)$. Following \cite{Blaschkecoval} we shall refer to $(p,\theta)$ as \emph{copolar coordinates}. Instead of the tangential angle $\theta$ itself it will often be convenient to use 
\begin{align}\label{alphadef}
\alpha:=\frac{e^{\imag\theta}}{2\imag}. 
\end{align}
\end{remark} 
\begin{example}
Some well-known class-three algebraic curves on which we will demonstrate our machinery are:
\begin{align*}
&(x^2+y^2)^2-4x(x^2+y^2)-4y^2=0, & \text{Cardioid.}\\
&(x^2+y^2)^2+18(x^2+y^2)-27=8(x^3-3xy^2), & \text{Deltoid.}\\
& y^2=x^3, &\text{Semicubical parabola.}
\end{align*}
These curves enjoy rather nice copolar representations:
\begin{align*}
p&=-4\sin^3\zav{\theta/3}, & \text{Cardioid.}\\
p&=\sin(3\theta), & \text{Deltoid.}\\
27 p&=4\tan^2\theta\sin\theta, &\text{Semicubical parabola.}
\end{align*}
See Example~\ref{copolarformulas} for derivation.
\end{example}

The following differential identities will be used repeatedly. 
\begin{lemma}\label{diffrulesnew} 
It holds 
\begin{align} 
\frac{\partial \theta}{\partial s}&=\kappa,\\ 
\frac{\partial p}{\partial \theta}&=p_c,\\ 
\frac{\partial p_c}{\partial \theta}&=\rho-p. 
\end{align} 
\end{lemma} 
\begin{proof} 
See \cite{Blaschkecoval}. 
\end{proof} 

\begin{lemma}\label{dualcurvelemmanew}
If a curve $\gamma$ satisfies
$$
f(x,y)=0,
$$
its dual curve $\gamma^\star$ satisfies
$$
f\zav{\frac{\sin\theta}{p},\frac{-\cos\theta}{p}}=0.
$$
In short
\begin{align}
f(x,y)=0 \quad \stackrel{D}{\longleftrightarrow} \quad
f\zav{\frac{\sin\theta}{p},\frac{-\cos\theta}{p}}=0.
\end{align}
\end{lemma}
\begin{proof}
Recall that for any planar curve $\gamma:=(x,y)$ parameterized by arc-length, its \textit{dual curve} $\gamma^\star:=(\tilde x,\tilde y)$ is given by
\begin{equation*}
\tilde x:=\frac{y'}{xy'-yx'},\qquad \tilde y:=\frac{-x'}{xy'-yx'}.
\end{equation*}
In copolar coordinates this reads
\begin{equation*}
\tilde x=\frac{\sin\theta}{p},\qquad \tilde y=\frac{-\cos\theta}{p}.
\end{equation*}
Since the dual transform is an involution this finishes the proof.
\end{proof}

\subsection{Covals} 
The next construction allows us to measure distances from an arbitrary pole rather than from the origin. It will also be important to us to consider points at infinity.  

Recall that the real  projective space $\mathbb{P}^2(\mathbb{R})$ is the set of equivalence classes of points in $\mathbb{R}^3\setminus\szav{0}$ under the relation $\sim$ defined by
$$
[x:y:z]\sim[t x:ty:tz],\qquad \forall t\in\mathbb{R}\setminus\szav{0}.
$$
To maintain the notation from the previous publication \cite{Blaschkecoval} we identify here finite points with complex numbers, i.e.
$$
[x:y:1]\equiv x+\imag y,
$$
and points at infinity we denote by
$$
[x:y:0]\equiv \infty (x+\imag y),\qquad (x,y)\ne(0,0).
$$
We also use the notation $\mathbb{C}^\star:=\mathbb{P}^2(\mathbb{R})$ and the name \textit{generalized complex numbers} for the projective space itself.
\begin{definition}
For every $a\in\mathbb{C}$ denote (with $a\ne0$ in the case of an infinite pole)
\begin{align*}
p(a)&:=p-\alpha \bar a-\bar\alpha a, & p(\infty a)&:=\lim_{t\to\infty}\frac{p(at)}{t}=p(a)-p.\\
p_c(a)&:=p_c-\imag\alpha \bar a+\imag\bar\alpha a, & p_c(\infty a)&:=\lim_{t\to\infty}\frac{p_c(at)}{t}=p_c(a)-p_c.
\end{align*}
\end{definition} 
\begin{remark} 
The quantity $p(a)$ is the signed distance from the point $a$ to the tangent of $\gamma$. Similarly, $p_c(a)$ is the signed distance from the normal of $\gamma$ to the same point. 
Meanwhile the quantity $p(\infty a)$ can be interpreted as $p(a)$ but for the tangent translated to the origin. Similarly for $p_c(\infty a)$.
\end{remark} 
\begin{remark}
For a pole at infinity, we have
$$
p(ta\infty)=tp(a\infty),\qquad \forall t\in\mathbb{R}\setminus\szav{0}.
$$
Thus to avoid some scaling issues, from here on, we will always represent a pole at infinity using a complex number $a$ of modulus 1, i.e. $|a|=1$. This still leaves a choice of sign of the representative.
\end{remark}
Since translations do not affect tangential angle or curvature, Lemma~\ref{diffrulesnew} remains valid for shifted coordinates.
\begin{lemma}\label{shifteddiff} 
For every finite $a\in\mathbb{C}$, 
\begin{align} 
\frac{\partial p(a)}{\partial\theta} &= p_c(a), & \frac{\partial p(\infty a)}{\partial\theta} &= p_c(\infty a), \\
\frac{\partial p_c(a)}{\partial\theta} &= \rho-p(a), & \frac{\partial p_c(\infty a)}{\partial\theta} &=-p(\infty a). 
\end{align} 
\end{lemma} 
\begin{proof} 
Immediate from the definitions. 
\end{proof} 

\begin{definition} 
Let $ a_1,\dots,a_m\in\mathbb C^\star$.  A \emph{coval} is a plane curve satisfying an equation 
$$
 F\zav{p(a_1),\dots,p(a_m)}=0 
$$
for some function 
$$ 
F:\mathbb R^m\to\mathbb R. 
$$
The points $a_j$ are called the \emph{poles} of the coval. 
\end{definition} 
The following examples illustrate the geometric meaning of the construction.
\begin{example} 
The coval equations 
\begin{align*} 
p(a)&=0,\\ 
p(a)&=R,\\ 
p(a)p(b)&=L^2,\\
p(a)p(b)&=-L^2,\\
p(\infty a)p(b)&=L^2. 
\end{align*} 
have as discriminant solutions: 
\begin{enumerate} 
\item the point $a$, or the circle centered at $a$ with zero radius; 
\item the circle with centre $a$ and radius $R$; 
\item the ellipse with foci $a$ and $b$;
 \item the hyperbola with foci $a$ and $b$;
\item the parabola with focus at $b$.
\end{enumerate} 
See \cite{Blaschkecoval}.
\end{example} 
\begin{remark} A coval equation usually admits many solutions. Every tangent line of a solution is, for instance, a solution itself. Among these solutions there exists a distinguished envelope, called the \emph{discriminant curve} or \emph{singular solution} which touches any other solution. Unless stated otherwise, whenever a coval equation is considered in the present paper, we shall always mean its discriminant curve. For details we refer to \cite{Blaschkecoval}. 
\end{remark} 
\subsection{Algebraic curves in coval form} 
\begin{definition}
Let $ \Omega_n $ denote the set of homogeneous polynomials $f(x,y,z)\in\mathbb C[x,y,z] $ satisfying 
\begin{align} 
f(tx,ty,tz)&=t^n f(x,y,z),\\ 
\overline{f(x,y,z)} &= f(\bar x,\bar z,\bar y). 
\end{align} 
\end{definition}
\begin{proposition}\label{classnrepresentation} 
Every real algebraic curve of class $n$ satisfies 
$$ 
f(p,\alpha,\bar\alpha)=0, 
$$ 
for some $ f\in\Omega_n$. 
\end{proposition} 
\begin{proof}
The dual curve of $\gamma$ denoted by $\gamma^\star$ is, by definition of class, a degree $n$ algebraic curve, i.e. there exists a polynomial $g$ of degree $n$ such that every point on $\gamma^\star$ satisfies $g(x,y)=0$. 

We write $g$ in homogeneous coordinates as follows:
$$
f(t,z,\bar z)=t^n g\zav{\frac{2x}{t},\frac{2y}{t}},\qquad z:=x+\imag y.
$$
Therefore $\gamma^\star$ is given by
$$
f\zav{1,\frac{z}{2},\frac{\bar z}{2}}=0,
$$
By Lemma~\ref{dualcurvelemmanew} we have that dual curve satisfy
$$
f\zav{1,\frac{e^{\imag\theta}}{2p\imag},-\frac{e^{-\imag\theta}}{2p\imag}}=0,
$$
or
$$
f\zav{p,\alpha,\bar \alpha}=0,
$$
which is what we want.
\end{proof}
\begin{definition}
We will say that the curve $\gamma$ given by
$$
f(p,\alpha,\bar\alpha)=0,\qquad f\in\Omega_n,
$$ 
is \textit{reducible} if the polynomial $f$ is reducible, i.e. it is a product of homogeneous polynomials of lower degree.

We say that $\gamma$ is \textit{irreducible} if it is not reducible.
\end{definition}

It would also be convenient to introduce a matrix analogue of the pedal coordinate.
\begin{definition}
Let $A\in \mathbb{C}^{n\times n}$. Then
\begin{align}
p(A):=pI-\alpha A^\star -\bar\alpha A.
\end{align}
\end{definition}

The famous result of Kippenhahn \cite{Kippenhahnorig,Kippenhahn} might be reformulated using this notation as follows
\begin{lemma} The Kippenhahn curve $C(A)$ of a matrix $A\in\mathbb{C}^{n\times n}$ satisfies
\begin{align}
\det\zav{p(A)}=0.
\end{align}
\end{lemma}
\begin{proof}
See \cite{Blaschkecoval}.
\end{proof}
\begin{example}
Notice that the polynomial defined
$$
f(p,\alpha,\bar\alpha):=\det\zav{pI-\alpha A^\star-\bar \alpha A},
$$
is in $\Omega_n$. 
\end{example}

\subsection{Eigenvalue representation}

The following lemma describes the so-called greedy expansion algorithm described in \cite{Blaschkecoval} restricted to the cubic case.
\begin{lemma}
Let $f\in\Omega_3$ be such that $f(x,0,1)$ is not identically zero. Then there exist $\lambda_1,\lambda_2,\lambda_3,\sigma\in \mathbb{C}^\star$ and a real number $t_1\in\mathbb{R}$ such that the discriminant curve of
$$
f(p,\alpha,\bar\alpha)=0
$$
also satisfies
\begin{align}
p(\lambda_1)p(\lambda_2)p(\lambda_3)=\frac{t_1}{4}p(\sigma).
\end{align}
\end{lemma}
\begin{proof}
See \cite{Blaschkecoval} for all the details. In short, the primary poles $\lambda_j$ are exactly the roots of $f(x,0,1)=0$ in the case deg$(f(x,0,1))=3$. The secondary pole $\sigma$ is the root of $\tilde f(x,0,1)$, and $t_1=\tilde f(1,0,0)$, where 
$$
\tilde f(x,y,z):=\frac{f(1,0,0)\prod_{j=1}^3(x-y\bar\lambda_j-z\lambda_j)-f(x,y,z)}{f(1,0,0)yz}.
$$ 
It can be shown that $\tilde f\in \Omega_1$. Here we assume $f(1,0,0)\ne0$. If $\tilde f=0$, we put $t_1=0$ and the choice of $\sigma$ is irrelevant. Otherwise the above construction gives a finite secondary pole whenever $t_1\ne0$.

This procedure works only generically. We can bypass the exceptional cases using a perturbation argument: i.e. we  introduce a small parameter $\epsilon$ to the function $f$, call it $f_\epsilon$. We repeat the greedy algorithm described above and obtain the representation
$$
p(\xi_1^{(\epsilon)})p(\xi_2^{(\epsilon)})p(\xi_3^{(\epsilon)})=\frac{t_1^{(\epsilon)}}{4}p(\sigma^{(\epsilon)}),
$$
with all the data finite.

As $\epsilon\to 0$ we obtain the eigenvalue expansion with some poles at infinity.
\end{proof}
\begin{remark}
If the curve in question is a Kippenhahn curve $C(A)$ the primary poles $\lambda_j$ are exactly the eigenvalues of $A$. The  pole $\sigma$, when $t_1>0$, is the so-called secondary value of $A$. It can be shown that $\sigma\in W(A)$. The number 
$$
t_1=\tr(A^\star A)-\sum_j|\lambda_j|^2,
$$ 
is always non-negative and measures how much the matrix $A$ deviates from being normal, which occurs exactly for $t_1=0$. 
\end{remark}
\begin{example}
Using the greedy expansion our standing examples admit the following coval form:
\begin{align*}
p(1)^3&=\frac{27}{4}p(0), & \text{Cardioid.}\\
p(\infty)p\zav{\infty e^{\imag\frac{\pi}{3}}}p\zav{\infty e^{-\imag\frac{\pi}{3}}}&=\frac14 p(0), & \text{Deltoid.}\\
p\zav{-\frac4{27}}p\zav{\imag\infty}^2&=\frac{4}{27}p(-\infty).& \text{Semicubical parabola.}
\end{align*}
We can see that neither the deltoid nor the semicubical parabola can be a Kippenhahn curve since the corresponding matrix would have to have infinite eigenvalues. The cardioid, on the other hand, is indeed (as mentioned in \cite{Blaschkecoval}) the Kippenhahn curve corresponding to the matrix
$$
A=\zav{\begin{array}{ccc}
1 & 3 & 3 \\
0 & 1 & 3\\
0 & 0 & 1
\end{array}}.
$$
\end{example}
The inequality $t_1\geq 0 $ is genuinely useful and can be used to show in some cases that a curve is \textit{not} a Kippenhahn curve. In a recent publication \cite{BlaschkeSpirals}, for instance, we showed that out of all the sinusoidal spirals, i.e. curves defined in polar coordinates $r^q=2\cos(q\varphi)$, where $q\in\mathbb{R}\setminus\szav{0}$ only those with $q=1/n$ for some $n\in\mathbb{N}$ are Kippenhahn curves.

But the characterization of the secondary value $\sigma\in W(A)$ is not sharp enough to be useful.

In the present paper we therefore replace eigenvalues as our primary poles by a  more geometric choice of poles which will lead to a solution of the attainment problem for irreducible Kippenhahn curves of $3\times3$ matrices.

\section{Triple points of class-three curves}\label{sec:triple}
\begin{definition}\label{def:triple}
Let $\gamma$ be an irreducible real class-three curve, given by $f(p,\alpha,\bar\alpha)=0$. A real projective point $\xi$ is called a \textit{triple point} of $\gamma$ if the restriction of $f$ to the projective line $p(\xi)=0$ has a single root of multiplicity three. The line in the original plane corresponding to that root is called the \textit{triple tangent} at $\xi$.
\end{definition}
\begin{remark}
For a finite point $\xi$ the definition is equivalent to
\begin{equation}\label{triplepointtest}
 f(\bar\xi+t\xi,1,t)=c(t-\omega)^3,\qquad c\ne0,\quad |\omega|=1.
\end{equation}
Indeed $p(\xi)=0$ means $p=\alpha\bar\xi+\bar\alpha\xi$, and for a real tangent $t=\bar\alpha/\alpha=-e^{-2\imag\theta}$. A real line through a finite point cannot be the line at infinity. 

Similarly, for a point at infinity $\xi=\infty e^{\imag\varphi}$ the definition is equivalent to
\begin{equation}\label{triplepointtestinf}
 f(2\imag t,e^{\imag\varphi},-e^{-\imag\varphi})=
\begin{cases}
c(t-t_0)^3, & t_0\in\mathbb{R},\\
c, & \text{triple tangent at infinity},
\end{cases}
\qquad c\ne0.
\end{equation}

The terminology ``triple point'' here refers to multiplicity of a tangent through $\xi$, not to the usual multiplicity of a point on a plane algebraic curve.
\end{remark}

\begin{remark} 
For class-three curves, it turns out there are only three possible manifestations of a triple point: 
\begin{enumerate} 
\item a cusp, 
\item a point of bitangency, 
\item an inflection point. 
\end{enumerate} 
\end{remark}
\begin{example}
For our standing examples the situation is as follows: 
\begin{itemize} 
\item the deltoid has three cusps; 
\item the cardioid has one cusp and two points of bitangency;
\item and the semicubical parabola has one cusp and one inflection point, but we will be counting it twice, for the reasons that will become clear later. 
\end{itemize} 
\end{example}

\subsection{Pl\"ucker classification}
The study of triple points is best done by looking at the dual curve. Since our curve has class three, its dual is a cubic. Recall that an irreducible real cubic is either smooth or has a single singularity, which is an ordinary node or a cusp. In the nodal case there is an important distinction: the node can be an isolated real point (an acnode), or a crossing of two real branches (a crunode).

The Pl\"ucker formulas (see, e.g., \cite{Fischer}) give a useful description of the possible degrees of our curves. Following the usual notation, let $d$ and $d^\star$ denote the degree and the class of $\gamma$, let $\delta^\star$ and $\kappa^\star$ be the numbers of ordinary nodes and cusps of its dual, respectively, and let $g$ denote the genus. Here these numbers refer to the complex projective curves, not just their real parts. Since an irreducible cubic can have at most one singularity, which must be an ordinary node or a cusp, the formulas
$$
d=d^\star(d^\star-1)-2\delta^\star-3\kappa^\star,\qquad
g=\frac{(d^\star-1)(d^\star-2)}{2}-\delta^\star-\kappa^\star
$$
apply to the dual cubic. Likewise the number of its smooth flexes over the complex numbers, and hence the number $\kappa$ of ordinary cusps of $\gamma$, is given by
$$
\kappa=3d^\star(d^\star-2)-6\delta^\star-8\kappa^\star.
$$
Substituting $d^\star=3$ we obtain the following three possibilities:
\begin{align*}
d^\star&=3,& d&=6,& \delta^\star&=0,& \kappa^\star&=0,& \kappa&=9,& g&=1,\\
d^\star&=3,& d&=4,& \delta^\star&=1,& \kappa^\star&=0,& \kappa&=3,& g&=0,\\
d^\star&=3,& d&=3,& \delta^\star&=0,& \kappa^\star&=1,& \kappa&=1,& g&=0.
\end{align*}
Thus class-three curves have degree three, four or six.

\begin{corollary}\label{class3types}
There are three possible configurations of triple points of an irreducible real algebraic curve of class three:
\begin{enumerate}
\item three distinct real cusps;
\item one real cusp and two distinct points of bitangency;
\item one real cusp and one real inflection point, the latter counted twice.
\end{enumerate}
\end{corollary}
\begin{proof}
Let $\gamma^\star$ denote the dual cubic. By definition, a triple point of $\gamma$ corresponds to a real line which meets $\gamma^\star$ at a single point with intersection multiplicity three. At a smooth point such a line is precisely an inflectional tangent. At an ordinary node the intersection multiplicity with an arbitrary line through the node is two, but for either of the branch tangents it is three. Similarly, at a cusp it is the unique tangent in the tangent cone that has intersection multiplicity three. These assertions also follow from B\'ezout's theorem, since the cubic is irreducible.

A smooth real cubic and a real cubic with an acnode have three real smooth inflection points, which are collinear. A crunodal or cuspidal real cubic, on the other hand, has only one real smooth inflection point; see \cite{ChenWang}.

In the first case, an acnode has no real branch tangents and hence makes no additional contribution. Dualizing the three smooth inflection points, we obtain three cusps of $\gamma$.

In the crunodal case, in addition to the inflectional tangent there are two real branch tangents at the node. In the original plane these correspond to two distinct points of contact of the same tangent line, i.e. two points of bitangency. The remaining triple point is a cusp.

Finally, in the cuspidal case the tangent at the cusp of the dual curve is a double line in the tangent cone. In the original plane it corresponds to an inflection point, which we count twice. The smooth flex of the dual cubic gives the remaining cusp.
\end{proof}
\begin{corollary}\label{threepointscor}
Every irreducible real algebraic curve of class three possesses exactly three real triple points counted with the multiplicities described above.
\end{corollary}

\subsection{Concurrency of tangent lines} 
\begin{theorem}\label{concurrencytheorem} 
Let $\gamma$ be an irreducible real class-three curve and let $$ \xi_1,\xi_2,\xi_3 $$ be its triple points. Then the tangent lines at $\xi_1,\xi_2,\xi_3$ meet in a single point 
$$ 
\chi\in\mathbb{C}^\star. 
$$ 
The point $\chi$ may be finite or infinite. 
\end{theorem} 
\begin{proof} We only need to consider the case (1) of Corollary~\ref{class3types}, since in the remaining cases there are only two distinct triple tangents, which, of course, meet at a single projective point.

Let $\gamma^\star$ denote the dual curve. Since $\gamma$ has class three, the dual curve is a cubic. The three cusps of $\gamma$ correspond to the three real smooth inflection points of $\gamma^\star$. These are collinear, as recalled in the proof of Corollary~\ref{class3types}. Dualizing back, the corresponding tangents of $\gamma$ pass through a single point. 
\end{proof} 
\begin{remark} The point $\chi$ is uniquely determined by $\gamma$. In the generic case it is finite. Whenever two of the corresponding tangents become parallel, the point $\chi$ moves to infinity. \end{remark} 
\begin{example} For the deltoid 
the three cusps are $ \xi_1=3, \xi_2=-\frac32+\frac{3\sqrt3}{2}\,\imag,\xi_3=-\frac32-\frac{3\sqrt3}{2}\,\imag. $ The corresponding tangent lines are concurrent at the origin. Thus $\chi=0$. 
\end{example} 
\begin{example}
The cardioid 
has one cusp at $\xi_1=0$ and a double tangent $x=-\frac12$ with points of bitangency at 
$$
\xi_{2,3}=-\frac12\pm \imag\frac{\sqrt{3}}{2}.
$$
The corresponding tangents intersect at $\chi=-\frac12$.
\end{example}
\begin{example}
The semicubical parabola $y^2=x^3$ has a cusp $\xi_1=0$ and an inflection point at infinity $\xi_{2,3}=\imag\infty$. The common intersection of the triple tangents is also at infinity $\chi=1\cdot\infty$.
\end{example}
See Appendix~\hyperref[app:triplepoints]{B} for a discussion of how the triple points can be computed effectively.

\section{The cuspic coval} 
\begin{figure}[htbp]
\centering

\includegraphics[width=.88\textwidth,trim=0bp 0bp 0bp 0bp,clip]{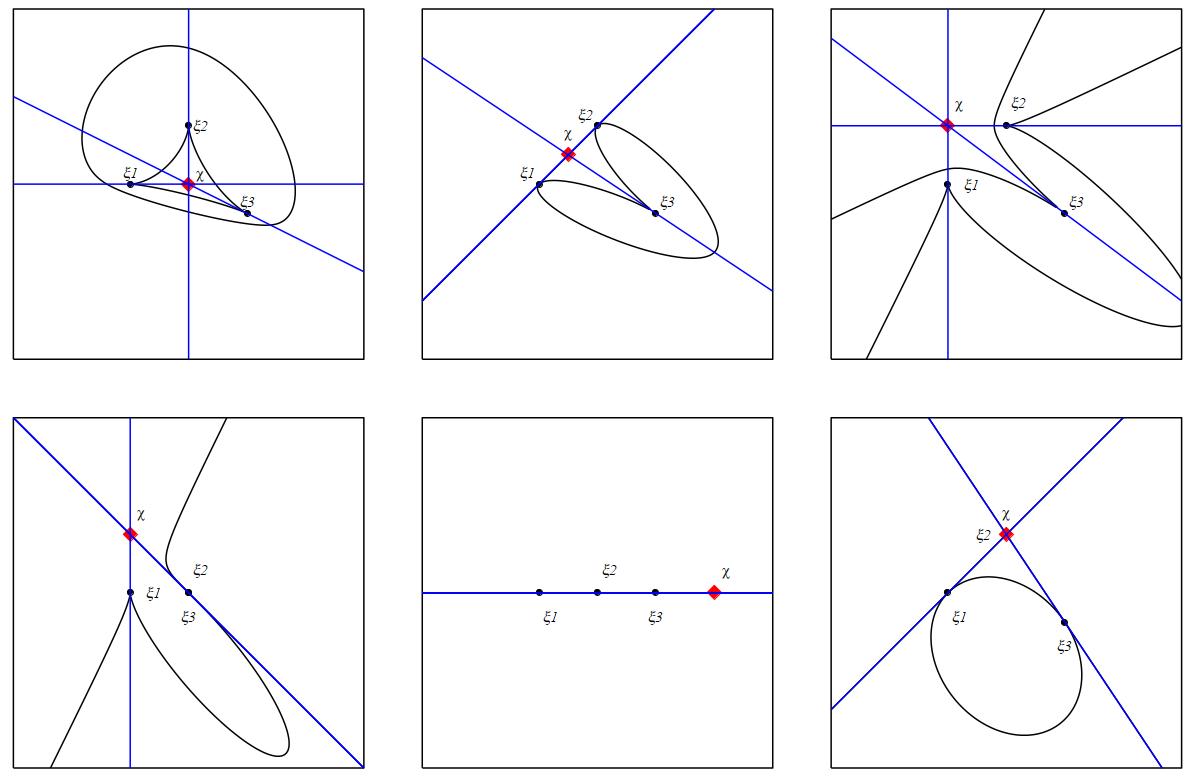}
\caption{Cuspic covals $p(\xi_1)p(\xi_2)p(\xi_3)=Rp(\chi)^3$ with $0<R<1$. Panels in reading order: (a) $\chi$ in the interior of the triangle $T=\operatorname{ch}\szav{\xi_1,\xi_2,\xi_3}$ (attainable); (b) $\chi$ in the interior of an edge (attainable, with a flat portion); (c) $\chi$ outside the triangle (not attainable); (d) a repeated primary pole (not attainable); (e) four collinear poles (reducible); (f) $\chi$ equal to a primary pole (reducible). The lines joining the primary poles to $\chi$ are shown in blue.}
\label{fig:gallery}
\end{figure}

\begin{definition}
Let $\xi_1,\xi_2,\xi_3,\chi\in\mathbb{C}^\star$ and $R\in\mathbb{R}$. We will call the discriminant curve of 
\begin{equation}\label{cuspicrepr0} 
p(\xi_1)p(\xi_2)p(\xi_3) = R\,p(\chi)^3, 
\end{equation}
a \textit{cuspic coval}, provided that the homogeneous polynomial
$$
f(p,\alpha,\bar\alpha ):=p(\xi_1)p(\xi_2)p(\xi_3)-Rp(\chi)^3
$$
is not identically zero.
\end{definition}
See Figure~\ref{fig:gallery}.

\begin{example}\label{normalex}
A cuspic coval with $R=0$, i.e. discriminant curve of 
$$
p(\xi_1)p(\xi_2)p(\xi_3)=0,
$$
reduces to three points $\xi_1,\xi_2,\xi_3$. 

For finite $\xi_j$'s this curve can easily be interpreted as a Kippenhahn curve. In fact, we can take the following normal matrix:
$$
A=\zav{\begin{array}{ccc}
\xi_1 & 0 &0 \\
0 & \xi_2 & 0 \\
0 & 0 & \xi_3
\end{array}}.
$$
This is because
$$
p(A)=\zav{\begin{array}{ccc}
p(\xi_1) & 0 &0 \\
0 & p(\xi_2) & 0 \\
0 & 0 & p(\xi_3)
\end{array}},
$$
and therefore
$$
\det\zav{p(A)}=p(\xi_1)p(\xi_2)p(\xi_3).
$$
\end{example}
\begin{lemma}\label{prop:reducibility}
The cuspic coval with $R\not=0$ is reducible if and only if $\chi=\xi_j$ for some $j$ or the 4 points $\chi,\xi_1,\xi_2,\xi_3$ are collinear.
\end{lemma}
\begin{proof}
If, say, $\chi=\xi_1$ (choosing identical representatives if the poles are at infinity), the cuspic polynomial obviously factors into the following product
$$
p(\xi_1)\zav{p(\xi_2)p(\xi_3)-Rp(\chi)^2}.
$$

If all four poles are collinear and their common line is not the line at infinity, translating and rotating the curve appropriately, we may assume that all the poles are real or real infinite. The expression
$$
\frac{p(\xi_1)p(\xi_2)p(\xi_3)-Rp(\chi)^3}{p^3}=g\zav{\frac{\sin \theta}{p}},
$$ 
is then a real polynomial in a single variable of degree at most three. If its degree is three, it has a real linear factor; if its degree is less than three, the homogeneous cuspic polynomial has $p$ as a factor. Either way, the cuspic coval is reducible in this case.

If all four poles lie on the line at infinity, the cuspic polynomial is homogeneous of degree three in $\sin\theta$ and $\cos\theta$ only. As a real homogeneous binary cubic, it necessarily has a real linear factor and is therefore reducible.

On the other hand, assume that our cuspic coval is reducible, i.e. it can be written as
$$
p(\xi_1)p(\xi_2)p(\xi_3)-Rp(\chi)^3=p(\eta)f(p,\alpha,\bar\alpha),
$$
where $\eta\in\mathbb{C}^\star$ and $f\in\Omega_2$.

If $\eta=\xi_j$ for some $j$, restriction to $p(\eta)=0$ immediately forces $\chi=\xi_j$. We may therefore assume otherwise. Geometrically, this means that any line passing through $\eta$ is a solution. In particular a line $p(\xi_j)=p(\eta)=0$ for any $j$ must  be a solution. But this forces $p(\chi)=0$. Therefore $\chi$ must lie on all three lines connecting $\xi_j$ and $\eta$. Either these three lines coincide and then all 4 points are collinear or $\chi=\eta$. But in this case any line through $\chi$ is a solution and inserting $p(\chi)=0$ into our equation yields
$$
p(\xi_1)p(\xi_2)p(\xi_3)=0,
$$
This is possible for every line only if $\chi=\xi_j$ for some $j$.
\end{proof}
\begin{corollary}
A cuspic coval is irreducible if and only if $R\not=0$, $\chi\notin\szav{\xi_1,\xi_2,\xi_3}$ and the 4 points $\chi,\xi_1,\xi_2,\xi_3$ are not all collinear.
\end{corollary}

\begin{proposition}
Let $\gamma$ be an irreducible cuspic coval. Then the points $\xi_1,\xi_2,\xi_3$ are the triple points of $\gamma$ and $\chi$ is the common intersection of the corresponding triple tangents.
\end{proposition}
\begin{proof}
This follows directly from the form of equation (\ref{cuspicrepr0}). Indeed, denote
$$
f(p,\alpha,\bar\alpha):=p(\xi_1)p(\xi_2)p(\xi_3)-Rp(\chi)^3.
$$
When both $\xi_j$ and $\chi$ are finite, we can see that
$$
f(\bar\xi_j+t\xi_j,1,t)=-R(\bar\xi_j-\bar\chi+t(\xi_j-\chi))^3.
$$
Thus each $\xi_j$ is a triple point by our definition (\ref{triplepointtest}). 

The case of infinite poles can be treated in exactly the same manner. Indeed, restricting the defining homogeneous cubic $f$ to the projective line $p(\xi_j)=0$, we obtain
$$
\left.f\right|_{p(\xi_j)=0}=-R\left.p(\chi)^3\right|_{p(\xi_j)=0}.
$$
Since $\chi\ne\xi_j$ by irreducibility, the right-hand side has precisely one projective root of multiplicity three. Thus $\xi_j$ is a triple point in this case as well.

The fact that $\chi$ is the intersection of the triple tangents is also immediate. A tangent of $\gamma$ which passes through $\xi_j$ satisfies $p(\xi_j)=0$. Thus the left-hand side of (\ref{cuspicrepr0}) vanishes and, therefore, the right-hand side must vanish as well. This is only possible when $p(\chi)=0$, i.e. the tangent passes through $\chi$ also.
\end{proof}

\begin{lemma}\label{cor:geometry}
For an irreducible cuspic coval, a non-repeated triple point $\xi_j$ is a cusp if its triple tangent contains no other primary pole. Two distinct primary poles on the same line through $\chi$ are points of bitangency. A repeated primary pole is an inflection point counted twice.
\end{lemma}
\begin{proof}
We first assume that all the poles are finite. Consider the following three possibilities.

\medskip\noindent\textit{(1) The line through $\xi_1$ and $\chi$ does not contain $\xi_2,\xi_3$.}
Observe that the line connecting $\xi_1$ and $\chi$  is a solution of (\ref{cuspicrepr0}) since $p(\xi_1)=p(\chi)=0$ therefore a tangent of $\gamma$ at some point.

We now differentiate (\ref{cuspicrepr0}) with respect to $\theta$ to obtain
$$
p_c(\xi_1)p(\xi_2)p(\xi_3)+
p(\xi_1)p_c(\xi_2)p(\xi_3)+
p(\xi_1)p(\xi_2)p_c(\xi_3)=3Rp(\chi)^2p_c(\chi).
$$
This equation must hold in particular for every tangent of $\gamma$. Using the tangent for which it holds $p(\xi_1)=p(\chi)=0$ we obtain
$$
p_c(\xi_1)p(\xi_2)p(\xi_3)=0,\qquad (p(\xi_1)=p(\chi)=0).
$$
Since $p(\xi_2)p(\xi_3)\not=0$ by assumption it must be true that 
$$
p_c(\xi_1)=0.
$$ 
Therefore we have simultaneously
$$
p(\xi_1)=p_c(\xi_1)=0,
$$
i.e. a distance from $\xi_1$ to both the tangent and to the normal is zero. This means $\xi_1$ is on the curve. 

We now show that the radius of curvature $\rho$ of $\gamma $ at this point $\xi_1$ is zero.

Because if so, we will see that $\xi_1$ is a point where $\gamma$ turns sharply ($\rho=0$) and has a single tangent  (since only a line connecting $\xi_1$ and $\chi$ solves (\ref{cuspicrepr0})). Sharp turn with single tangent = a cusp. 

To prove that $\rho=0$ we differentiate (\ref{cuspicrepr0}) with respect to $\theta$ twice to obtain
\begin{align*}
(\rho-p(\xi_1))p(\xi_2)p(\xi_3)+ O\zav{p(\xi_1)}+O\zav{p_c(\xi_1)}=6R p(\chi) p_c(\chi)^2+3R p(\chi)^2(\rho-p(\chi)).
\end{align*}
For our chosen line this implies
\begin{align*}
\rho p(\xi_2)p(\xi_3)=0,\qquad (p(\xi_1)=p_c(\xi_1)=p(\chi)=0.)
\end{align*}
Thus
$$
\rho=0,
$$
as promised.
To see that this is an ordinary cusp rather than a higher-order singularity, differentiate a third time. All terms except the following vanish at the chosen tangent:
$$ \frac{d\rho}{d\theta}p(\xi_2)p(\xi_3)=6R p_c(\chi)^3. $$
The right-hand side is nonzero, since $\chi\ne\xi_1$. Thus the radius of curvature has a simple zero, and our curve has an ordinary cusp at $\xi_1$.

\medskip\noindent\textit{(2) The line through $\chi$ contains two distinct primary poles $\xi_1,\xi_2$.} By the preceding proposition both $\xi_1$ and $\xi_2$ are triple points and their triple tangents are the lines joining them to $\chi$. Since these lines coincide, the two distinct points are points of contact of the same tangent, i.e. points of bitangency.

\medskip\noindent\textit{(3) Two primary poles coincide, say $\xi_1=\xi_2$.} In this case, the cuspic equation reads
$$
p(\xi_1)^2p(\xi_3)=Rp(\chi)^3.
$$
At the common tangent $p(\xi_1)=p(\chi)=0$, we have $p(\xi_3)\ne0$ by irreducibility. Hence the corresponding point of the dual cubic is singular and its tangent cone is the double line $p(\xi_1)=0$. This is precisely the cuspidal case of Corollary~\ref{class3types}, so $\xi_1$ is an inflection point counted twice.

\medskip Finally, if some poles are infinite, choose a projective change of coordinates making all four poles finite. Incidence, orders of contact, cusps and inflection points are preserved by such a change, and the homogeneous coval equation retains its form, with a possibly rescaled $R$. The same conclusions therefore hold in the original coordinates.
\end{proof}

\section{Existence and uniqueness of the cuspic representation}\label{sec:representation}
%We have seen that the four poles of an irreducible cuspic coval can be recovered from its geometry. Conversely, every irreducible class-three curve possesses three triple points and a uniquely determined intersection of their triple tangents. What remains to be shown is that these points actually yield a cuspic representation of the curve. The following theorem establishes this fact, including the cases in which some of the poles are infinite or coincide.
\begin{theorem}[Cuspic representation theorem]\label{uniquecuspictheorem}
Every irreducible real algebraic curve $\gamma$ of class three admits the representation
$$
p(\xi_1)p(\xi_2)p(\xi_3)=Rp(\chi)^3,
$$
where $\xi_1,\xi_2,\xi_3\in\mathbb C^\star$ are the triple points of $\gamma$, counted with multiplicity, $\chi\in\mathbb C^\star$ is the common intersection of their triple tangents, and $R\in\mathbb R\setminus\{0\}$.

All four poles are unique as projective points, up to permutation of the primary poles $\xi_j$. Under our normalization of poles at infinity, the absolute value $|R|$ is also unique. If all four poles are finite, then $R$ itself is unique.
\end{theorem}
\begin{proof}
Let $f\in\Omega_3$ be the irreducible homogeneous polynomial
defining $\gamma$ in copolar coordinates. Consider the cubic
polynomial
$$
    g:=p(\xi_1)p(\xi_2)p(\xi_3)-Rp(\chi)^3,
$$
where $R$ is chosen so that $g$ vanishes for an arbitrary tangent of $\gamma$ not passing through $\chi$, i.e.
\begin{equation}\label{eq:R}
    R:=\frac{p(\xi_1)p(\xi_2)p(\xi_3)}{p(\chi)^3}.
\end{equation}
Notice that $R\ne0$ since a tangent not passing through $\chi$ cannot pass through any of the triple points $\xi_j$ either. Also, $\chi$ cannot coincide with any $\xi_j$, since there are at least two distinct triple tangents through $\chi$ but only one tangent through each triple point. In particular, $g$ is not identically zero.

We count the zeros of the two terms in $g$ on the dual cubic, or on its normalization if it is singular. If the three triple tangents are distinct, each $p(\xi_j)$ vanishes to order three at the corresponding point of the dual cubic. The line $p(\chi)=0$ passes through these three distinct points and hence, by B\'ezout's theorem, has a simple intersection at each of them. Thus both terms in $g$ vanish to order at least three at each of these points.

If two distinct primary poles share a triple tangent, the corresponding point of the dual cubic is a node. On its two branches the orders of vanishing of the two corresponding pedal forms are $(2,1)$ and $(1,2)$, respectively. Their product therefore vanishes to order three on each branch. The line $p(\chi)=0$ also passes through the remaining smooth flex, so its intersection multiplicity at the node is exactly two and it vanishes to order one on each branch. At the remaining smooth flex both terms in $g$ vanish to order three.

If a primary pole is repeated, the corresponding point of the dual cubic is a cusp. The pedal form of the repeated pole vanishes to order three along its branch, so its square vanishes to order six. Since the line $p(\chi)=0$ passes also through the remaining smooth flex, it vanishes to order two along the cuspidal branch and to order one at the smooth flex. Again, both terms in $g$ vanish to order at least six at the cusp and three at the remaining flex.

In all three cases $g$ thus has at least nine zeros on the dual cubic, counted with multiplicity.

By our choice of $R$, the polynomial $g$ has at least one
additional zero on the dual cubic. Consequently, the two
cubics $f=0$ and $g=0$ have at least ten intersections,
counted with multiplicity. By B\'ezout's theorem they
must have a common component. Since $f$ is irreducible
and both polynomials are of degree three, they must be
proportional. Hence
$$
    p(\xi_1)p(\xi_2)p(\xi_3)=Rp(\chi)^3
$$
holds for every tangent of $\gamma$.

The uniqueness of the four poles as projective points
(up to permutation of the primary poles) follows from
the preceding results, while the uniqueness of $|R|$
follows immediately from the formula above and our
normalization of poles at infinity. If all four poles
are finite, there is no ambiguity in the sign of $R$,
and hence $R$ itself is unique.
\end{proof}
\begin{remark}
Once the triple points $\xi_1,\xi_2,\xi_3$ and the common intersection of their triple tangents $\chi$ are known, a single additional tangent not passing through $\chi$ determines the entire curve.
\end{remark}

\begin{example}
Let us determine the cuspic representations of our three
standing examples. Recall that for the cardioid we have the following triple points and the intersection of their triple tangents:
$$
    \xi_1=0,\qquad
    \xi_{2,3}=-\frac12\pm\imag\frac{\sqrt3}{2},
    \qquad \chi=-\frac12.
$$
Evaluating the formula for $R$ at the tangent $x=4$ we obtain
$$
    R=\frac{4\cdot\zav{\frac92}^2}
    {\zav{\frac92}^3}=\frac89.
$$

For the deltoid we have
$$
    \xi_1=3,\qquad
    \xi_{2,3}=-\frac32\pm\imag\frac{3\sqrt3}{2},
    \qquad \chi=0.
$$
Evaluating at the tangent $x=-1$ yields
$$
    R=\frac{(-4)\cdot\zav{\frac12}^2}{(-1)^3}=1.
$$

Finally, for the semicubical parabola we have
$$
    \xi_1=0,\qquad
    \xi_2=\xi_3=\imag\infty,\qquad \chi=\infty.
$$
Recalling its copolar representation
$$
    27p\cos^2\theta=4\sin^3\theta
$$
and the fact that
$$
    p(\imag\infty)=\cos\theta,\qquad
    p(\infty)=-\sin\theta,
$$
we immediately obtain $R=-\frac4{27}$.

Thus, the cuspic representations of our three standing
examples are as follows:
\begin{align*}
    p(0)
    p\zav{-\frac12+\imag\frac{\sqrt3}{2}}
    p\zav{-\frac12-\imag\frac{\sqrt3}{2}}
    &=\frac89 p\zav{-\frac12}^3,
    &\text{Cardioid.}\\
    p(3)
    p\zav{-\frac32+\imag\frac{3\sqrt3}{2}}
    p\zav{-\frac32-\imag\frac{3\sqrt3}{2}}
    &=p(0)^3,
    &\text{Deltoid.}\\
    p(0)p\zav{\imag\infty}^2
    &=-\frac4{27}p(\infty)^3,
    &\text{Semicubical parabola.}
\end{align*}
\end{example}

\section{The Attainment Theorem}\label{sec:attainment}
\subsection{Necessary conditions}

\begin{proposition}\label{prop:necessary} An irreducible cuspic coval is never the Kippenhahn curve of some matrix $A\in\mathbb C^{3\times3}$ unless $\xi_1,\xi_2,\xi_3\in\mathbb{C}$, $\chi\in \operatorname{ch}\szav{\xi_1,\xi_2,\xi_3}$ and $0<R<1$.
\end{proposition}
First we show the necessary conditions under the assumption that all four poles are finite. 

\begin{proof}[Proof of Proposition~\ref{prop:necessary} for finite poles]
Since the curve is irreducible, $R\ne0$. Translating the curve, we may also assume that $\chi=0$.

Denote
$$
f(x,y,z):=\prod_{j=1}^3(x-y\overline{\xi_j}-z\xi_j)-Rx^3.
$$
Suppose that there exists a matrix $A$ such that
$$
f(x,y,z)\propto \det\zav{xI-yA^\star-zA}.
$$
The crucial, well known, observation is that for any complex number $b\not=0$ the cubic polynomial
\begin{align*}
g_b(t):=f\zav{t,\frac{b}{2\imag},\overline{\zav{\frac{b}{2\imag}}}}
%=(1-R) t^3- (\xi_{12}+\xi_{13})t^2+\xi_{12}\xi_{13}t,\qquad \xi_{jk}:=\Im(\xi_j\bar\xi_k),
\end{align*}
has three real roots, counted with multiplicity (which are the eigenvalues of the Hermitian matrix $(bA^\star -\bar b A)/(2\imag)$). We will say that $g_b(t)$ is \textit{hyperbolic}.

We will show that if $R>1, R<0$ or $0\not\in T:=\operatorname{ch}\szav{\xi_1,\xi_2,\xi_3}$ there exists $b$ such that $g_b(t)$ is not hyperbolic.

Observe
\begin{align*}
g_b(t)&=\prod_{j=1}^3(t-b_j)-Rt^3=(1-R)t^3-(b_1+b_2+b_3)t^2+(b_1b_2+b_1b_3+b_2b_3)t-b_1b_2b_3,
\end{align*}
where $b_j:=\Im(b\overline{\xi_j}).$ A standard calculation also shows that the discriminant of this polynomial can be expressed as follows:
\begin{align*}
\Delta(R)&:=-27 R^{2}(b_1b_2b_3)^2
-2R\zav{b_1b_2+b_2b_3-2b_1b_3} 
\zav{b_1b_2+b_1b_3-2b_2b_3}
\zav{b_2b_3+b_1b_3-2b_1b_2}\\
&+(b_1-b_2)^2(b_1-b_3)^2(b_2-b_3)^2.
\end{align*}
The proof basically boils down to showing that $\Delta(R)<0$ for some $b$ unless $0<R<1$ and $0\in T$. 

To that end it will be important to consider barycentric coordinates of $0$ with respect to the triangle $T$, that is real numbers $a_1,a_2,a_3\in\mathbb{R}$ such that
$$
a_1\xi_1+a_2\xi_2+a_3\xi_3=0,\qquad a_1+a_2+a_3=1.
$$
Remember that $0\in T$ if and only if $a_j\geq 0$ $\forall j$ and $0\not\in T$ if $\exists a_j<0$. 

Routine computation shows that
$$
a_1=\frac{\xi_{23}}{W},\qquad a_2=\frac{-\xi_{13}}{W},\qquad
a_3=\frac{\xi_{12}}{W},\qquad \xi_{jk}:=\Im\zav{\xi_j\overline{\xi_k}},
$$
where 
$$
W:=\xi_{12}-\xi_{13}+\xi_{23}=\frac{1}{2\imag}\det\zav{\begin{array}{ccc}
1& \xi_1& \overline{\xi_1}\\
1& \xi_2& \overline{\xi_2}\\
1& \xi_3& \overline{\xi_3}
\end{array}},
$$
is twice the signed area of our triangle and it holds $W=0$ if and only if the three points $\xi_1,\xi_2,\xi_3$ are collinear. For now we consider only the non-degenerate case $W\not=0$.

We now split the proof into multiple cases.
\begin{enumerate}
\item If $R>1$, choose a nonzero $b$ such that $b_1+b_2+b_3=0$. Such a $b$ always exists, and since $W\ne0$ the numbers $b_j$ cannot all be zero. Then
$$
g_b'(t)=3(1-R)t^2-\frac12\sum_{j=1}^3 b_j^2<0.
$$
Consequently $g_b$ has precisely one real root, which is simple, and is not hyperbolic.
\item Generally, one of the barycentric coordinates $a_j$ must be positive (otherwise they cannot sum up to 1). Say $a_3>0$. We choose $b=\xi_1-\xi_2$. For this we have
\begin{align*}
\Delta(R)&=-27 R^2 a_3^4(1-a_3)^2 W^6+4a_3^3 R W^6.\\
\end{align*}
If $a_3=1$ then, obviously $\Delta(R)=4RW^6<0$ for $R<0$. If $a_3\not=1$ we have two roots:
\begin{align*}
\Delta(0)&=0,\qquad \Delta(R_1)=0, &  R_1&:=\frac{4}{27 a_3(1-a_3)^2}>0.
\end{align*}
Since $\lim_{R\to\infty}\Delta(R)=-\infty$ these facts show $\Delta(R)<0$ for $R<0$.
\item
For the case $0\not\in T$ at least one of the barycentric coordinates is negative. Say $a_3<0$. We will choose $b=\xi_1-\xi_2$ as before. Now the second root of $\Delta$ is negative, i.e. $R_1<0$ and therefore $\Delta(R)<0$ for $R>0$. 

\item The case $R=1$ is impossible since the coefficient of $p^3$ in the cuspic polynomial vanishes, whereas the Kippenhahn polynomial of a $3\times3$ matrix is necessarily monic of degree three in $p$.
\end{enumerate}

Now, for the degenerate case when $W=0$, the three primary poles are collinear. Since the curve is irreducible, their common line does not contain $\chi=0$. Choose a nonzero $b$ parallel to this line. Then $b_1=b_2=b_3=s\ne0$. Then
$$
g_b(t)=(t-s)^3-Rt^3.
$$
For $R\ne0,1$ this polynomial has precisely one real root $s/(1-\sqrt[3]{R})$, which is simple, and is therefore not hyperbolic. The case $R=1$ has already been excluded, and $R=0$ contradicts irreducibility.
\end{proof}

\begin{lemma}\label{finitepoleslema}
If an irreducible cuspic coval is the Kippenhahn curve
of a $3\times3$ matrix, then all four poles are finite.
\end{lemma}
\begin{proof}
Since the primary poles $\xi_1,\xi_2,\xi_3$ are points
on the curve and every Kippenhahn curve is bounded,
all three primary poles must be finite.

Suppose by way of contradiction that $\chi$ is infinite.
Rotating the curve, we may assume $\chi=\infty$.
Thus the cuspic equation reads
$$
p(\xi_1)p(\xi_2)p(\xi_3)=Rp(\infty)^3.
$$
Let us introduce a small real parameter $\epsilon$
and define, for every pole $\xi=[a:b:c]$,
the perturbed pedal form
$$
p_\epsilon(\xi):=(c-\epsilon a)p-(a-\imag b)\alpha-\bar\alpha(a+\imag b)=p(\xi)-\epsilon p a.
$$
Consider now the perturbed cuspic equation
\begin{align}\label{perturbedcuspic}
p_\epsilon(\xi_1)p_\epsilon(\xi_2)p_\epsilon(\xi_3)
=Rp_\epsilon(\infty)^3.
\end{align}
For every finite pole $\xi$ we have
$$
p_\epsilon(\xi)
=p(\xi)-\epsilon p\Re\xi
=(1-\epsilon\Re\xi)
p\zav{\frac{\xi}{1-\epsilon\Re\xi}},
$$
whereas
$$
p_\epsilon(\infty)
=p(\infty)-\epsilon p
=-\epsilon p\zav{-\frac1\epsilon}.
$$
Thus, for sufficiently small nonzero $\epsilon$,
equation \eqref{perturbedcuspic} is a cuspic equation
with finite poles
$$
\xi_j^{(\epsilon)}
=\frac{\xi_j}{1-\epsilon\Re\xi_j},
\qquad
\chi^{(\epsilon)}=-\frac1\epsilon,
$$
and coefficient
$$
R^{(\epsilon)}
=\frac{(-\epsilon)^3R}
{\prod_{j=1}^3(1-\epsilon\Re\xi_j)}.
$$
We now show that the perturbed cuspic coval is
also a Kippenhahn curve. To that end, observe that
our perturbation amounts to replacing
$p(\infty)$ by $p(\infty)-\epsilon p$ while keeping
$p$ and $p(\imag\infty)$ unchanged.
In particular, we have
$$
p_\epsilon(A)
=p(A)-\epsilon pH
=p(I-\epsilon H)-\alpha A^\star-\bar\alpha A,\qquad H:=\frac{A+A^\star}{2}.
$$
Since $G_\epsilon:=I-\epsilon H$ is positive definite
for sufficiently small $|\epsilon|$, putting
$$
A_\epsilon:=G_\epsilon^{-1/2}AG_\epsilon^{-1/2},
$$
we obtain
$$
p_\epsilon(A)
=G_\epsilon^{1/2}p(A_\epsilon)G_\epsilon^{1/2}.
$$
Consequently,
$$
\det p_\epsilon(A)
=\det(G_\epsilon)\det p(A_\epsilon),
$$
showing that the perturbed cuspic coval is indeed
the Kippenhahn curve of $A_\epsilon$.
Moreover, irreducibility is preserved since the
substitution $p(\infty)\mapsto p(\infty)-\epsilon p$
is an invertible linear substitution in the
homogeneous variables.

By the necessary conditions already proved for
finite poles, we must therefore have
$$
\chi^{(\epsilon)}\in
\operatorname{ch}\szav{\xi_1^{(\epsilon)},
\xi_2^{(\epsilon)},\xi_3^{(\epsilon)}}.
$$
However, as $\epsilon\to0$, we have
$$
\xi_j^{(\epsilon)}\to\xi_j,\qquad
|\chi^{(\epsilon)}|\to\infty.
$$
Thus the primary poles remain bounded while the
secondary pole escapes to infinity, a contradiction.
\end{proof}

This completes the proof of Proposition~\ref{prop:necessary}.

\subsection{Matrix representation}
\begin{proposition}\label{prop:construction}
Let $\gamma$ be a cuspic coval with finite poles and
$$
\chi\in\operatorname{ch}\szav{\xi_1,\xi_2,\xi_3}, \qquad 0< R<1.
$$
Then $\gamma=C(A)$ for a matrix $A$ given by
$$
A:=G^{-\frac12}BG^{-\frac12},
$$
where
$$
B:=\zav{\begin{array}{ccc}
\xi_1 & \chi\sqrt{R\chi_3} & \imag\chi\sqrt{R\chi_2} \\
\chi\sqrt{R\chi_3} & \xi_2 & \chi\sqrt{R\chi_1} \\
-\imag\chi\sqrt{R\chi_2} &  \chi\sqrt{R\chi_1} & \xi_3
\end{array}},\qquad 
G:=\zav{\begin{array}{ccc}
1 & \sqrt{R\chi_3} & \imag\sqrt{R\chi_2} \\
\sqrt{R\chi_3} & 1 & \sqrt{R\chi_1} \\
-\imag \sqrt{R\chi_2} & \sqrt{R\chi_1} & 1
\end{array}},
$$
where 
$\chi_j$ are barycentric coordinates of $\chi$, i.e. $\chi_j\geq 0$, $\sum_j\chi_j=1$ and $\sum_j\chi_j\xi_j=\chi$.
\end{proposition}
\begin{proof}
The matrix $G$ is positive definite, since  the determinants of its leading principal minors are
\begin{align*}
G_{11}&=1>0,\\
\det\zav{\nadsebou{1}{\sqrt{R\chi_3}}\nadsebou{\sqrt{R\chi_3}}{1}}&=1-R\chi_3>0,\\
\det(G)&=1+\imag\sqrt{R^3\chi_1\chi_2\chi_3}-\imag\sqrt{R^3\chi_1\chi_2\chi_3}-R(\chi_1+\chi_2+\chi_3)=1-R>0.
\end{align*}
Thus Hermitian $G^{-\frac12}$ exists.

Finally,
\begin{align*}
(1-R)\det\zav{p(A)}&=\det(G)\det\zav{p(A)}=\det\zav{G^{\frac12}p(A)G^{\frac12}}=\det\zav{p G-\frac{e^{\imag\theta}}{2\imag} B^\star+\frac{e^{-\imag\theta}}{2\imag} B}\\
&=\det\zav{\begin{array}{ccc}
p(\xi_1) & p(\chi)\sqrt{R\chi_3} & \imag p(\chi) \sqrt{R\chi_2}\\
p(\chi)\sqrt{R\chi_3} & p(\xi_2) &  p(\chi)\sqrt{R\chi_1}\\
-\imag p(\chi)\sqrt{R\chi_2} & p(\chi)\sqrt{R\chi_1} & p(\xi_3).
\end{array}}=p(\xi_1)p(\xi_2)p(\xi_3)-Rp(\chi)^3.
\end{align*}
Finishing the proof.

\end{proof}

\subsection{Flat parts}
The following definition is taken from \cite{RodmanSpitkovsky2}.
\begin{definition}
A \textit{flat portion} on the boundary of $W(A)$ is a maximal (in the sense of set inclusion) nontrivial complex segment
$$
[z_1,z_2]\subset\partial W(A).
$$
\end{definition}
\begin{proposition}\label{prop:flat}
Let $A\in\mathbb{C}^{3\times3}$ be such that $C(A)$ is irreducible and satisfies
\begin{align*}
p(\xi_1)p(\xi_2)p(\xi_3)=Rp(\chi)^3, 
\end{align*}
for some $\xi_1,\xi_2,\xi_3\in \mathbb{C}$, $\chi\in T:=\operatorname{ch}\szav{\xi_1,\xi_2,\xi_3}$ and $R\in (0,1)$. 

If $W(A)$ has a flat portion, then $\chi\in\partial T\setminus\szav{\xi_1,\xi_2,\xi_3}$.

If $\chi\in(\xi_j,\xi_k)$ then $W(A)$ has a flat portion equal to $[\xi_j,\xi_k]$. 
\end{proposition}

\begin{proof} 
From the proof of Theorem 1.2 in \cite{RodmanSpitkovsky2} we can see that $W(A)$ has a flat portion if and only if there exists a tangent of $C(A)$ such that $p(A)$ has rank one.

Since the numerical range is uniquely determined by the Kippenhahn curve, we may assume without loss of generality that $A$ is the matrix constructed in Proposition~\ref{prop:construction}. The proof of this proposition shows that $p(A)$ is congruent to 
$$
p_G(B):=\zav{\begin{array}{ccc}
p(\xi_1) & ap(\chi) & bp(\chi)\\
\bar a p(\chi) & p(\xi_2) & c p(\chi)\\
\bar b p(\chi) & \bar c p(\chi) & p(\xi_3),
\end{array}}
$$
where 
$$
a=\sqrt{R\chi_3},\qquad
b=\imag\sqrt{R\chi_2},\qquad
c=\sqrt{R\chi_1},
$$
where $\chi_j$ denotes the barycentric coordinates of $\chi$, i.e. $\chi_1,\chi_2,\chi_3\geq 0$, $\chi_1+\chi_2+\chi_3=1$, $\chi_1\xi_1+\chi_2\xi_2+\chi_3\xi_3=\chi$.

If the tangential angle $\theta$ for our tangent is such that $p(\chi)=0$ then we have
$$
p_G(B)=\zav{\begin{array}{ccc}
p(\xi_1) & 0 & 0\\
0 & p(\xi_2) & 0\\
0 & 0 & p(\xi_3),
\end{array}}
$$
and a diagonal matrix is rank one if and only if two of its diagonal entries, say $p(\xi_1),p(\xi_2)$, are zero. But then it holds for a single tangent of $C(A)$: $p(\chi)=p(\xi_1)=p(\xi_2)=0$ and that means that points $\chi,\xi_1,\xi_2$ are collinear. Since $\chi$ must belong to the closed triangle $\operatorname{ch}\szav{\xi_1,\xi_2,\xi_3}$ we must have $\chi\in[\xi_1,\xi_2]$. Since $C(A)$ is irreducible $\chi \in (\xi_1,\xi_2)$. This is exactly what we want.

Suppose therefore that our tangent is such that $p(\chi)\ne0$.
For a rank-one Hermitian matrix $M$ we have
$$
M_{11}M_{22}M_{33}=M_{12}M_{23}M_{31},
$$
as follows immediately by writing $M=\pm vv^\star$ for some vector $v$ (see \cite{HornJohnson}). Applying this identity to $p_G(B)$ we obtain
$$
p(\xi_1)p(\xi_2)p(\xi_3)=ac\bar b p(\chi)^3.
$$
Comparing with the cuspic equation and using $p(\chi)\ne0$, we must have
$$
R=ac\bar b=-\imag\sqrt{R^3\chi_1\chi_2\chi_3},
$$
which is impossible for $R>0$.

Conversely, suppose that $\chi\in(\xi_1,\xi_2)$. Then $\chi_3=0$, so $a=0$. At the line through $\xi_1,\xi_2,\chi$ the matrix $p_G(B)$ is diagonal with entries $0,0,p(\xi_3)$, where $p(\xi_3)\ne0$ by irreducibility. Its kernel is spanned by the first two coordinate vectors. The corresponding kernel of $p(A)$ is obtained by applying $G^{1/2}$ to these vectors. Since the leading $2\times2$ principal submatrix of $G$ is the identity, the resulting vectors are orthonormal. The compression of $A$ to this subspace is thus the leading $2\times2$ principal submatrix of $B$, namely $\operatorname{diag}(\xi_1,\xi_2)$. Since $p(A)$ is Hermitian of rank one, the corresponding double eigenvalue of the Hermitian projection is extremal. The associated flat portion is exactly the numerical range of this compression, i.e. $[\xi_1,\xi_2]$.
\end{proof}

Combining Propositions~\ref{prop:necessary}, \ref{prop:construction} and \ref{prop:flat}, we obtain Theorem~\ref{mainth}.
\subsection{Reducible cuspic covals}
The irreducibility hypothesis in Theorem~\ref{mainth} is essential. For example, if $R=0$, the equation is independent of $\chi$ and for finite primary poles is attained by $\operatorname{diag}(\xi_1,\xi_2,\xi_3)$. More generally a reducible cubic has no canonical cuspic data, and the value of $R$ need not indicate normality.

\appendix
\section{Algebraic curves in copolar coordinates}\label{app:copolar}
\begin{lemma}
An algebraic curve that satisfies
$$
f(x,y)=0,
$$
for some polynomial $f$, also satisfies
\begin{align}
\tilde f(p,\theta):={\rm discrim}\zav{f(\sin\theta p+\cos\theta p_c,-\cos\theta p+\sin\theta p_c),p_c}=0.
\end{align}
\end{lemma}
\begin{proof}
Differentiating the equation $f(x,y)=0$ with respect to arc-length yields:
$$
\cos\theta f_x+\sin\theta f_y=0.
$$
Also, by definition
$$
p=-y\cos\theta+x\sin\theta.
$$
Eliminating $x,y$ from these three equations yields the desired result. To that end observe that 
$$
x=p\sin\theta+\cos\theta p_c,\qquad
y=-p\cos\theta+\sin\theta p_c.
$$
\end{proof}

\begin{example}\label{copolarformulas}
Our standing examples are:
\begin{align*}
&(x^2+y^2)^2-4x(x^2+y^2)-4y^2=0,
& \text{Cardioid.}\\
&(x^2+y^2)^2+18(x^2+y^2)-27=8(x^3-3xy^2),
& \text{Deltoid.}\\
&y^2=x^3,
&\text{Semicubical parabola.}
\end{align*}
Using the previous lemma, we can obtain copolar
equations for them.
Starting with the cardioid, i.e.
$$
f(x,y):=(x^2+y^2)^2-4x(x^2+y^2)-4y^2,
$$
we can see that
$$
\tilde f=4096p^3\zav{
4p^3-12\sin\theta\,p^2
-(21+6\cos(2\theta))p-4\sin^3\theta}.
$$
The factor $p^3$ corresponds to the cusp at the
origin and can be ignored. The reader can verify
that the remaining factor is solved by putting
$$
p=-4\sin^3\zav{\frac{\theta}{3}}.
$$

Similarly, for the deltoid we have
$$
\tilde f=4096(p-3\sin\theta)^3
(p-\sin(3\theta))
\zav{4p^2+12p\sin\theta-18\cos(2\theta)-9}^3.
$$
The factor $(p-3\sin\theta)^3$ corresponds to
the cusp at $3$. Moreover, we have
$$
4p^2+12p\sin\theta-18\cos(2\theta)-9
=4p\zav{\frac{-3+3\imag\sqrt{3}}{2}}
p\zav{\frac{-3-3\imag\sqrt{3}}{2}},
$$
so the remaining two cubed linear factors
correspond to the other two cusps of the deltoid.
These factors can be ignored. What remains is
the factor $p-\sin(3\theta)$ which describes
the deltoid.

Finally, for the semicubical parabola we obtain
$$
\tilde f=-p^3
\zav{27p\cos^2\theta-4\sin^3\theta}.
$$
Again, the factor $p^3$ corresponds to the cusp
at the origin and can be ignored.

In conclusion,
\begin{align*}
p&=-4\sin^3\zav{\theta/3},
&\text{Cardioid.}\\
p&=\sin(3\theta),
&\text{Deltoid.}\\
27p&=4\tan^2\theta\sin\theta,
&\text{Semicubical parabola.}
\end{align*}
\end{example}

\section{How to compute triple points}\label{app:triplepoints}
\begin{proposition}\label{prop:compute}
Let $f\in\Omega_3$ define an irreducible class-three curve
$$
f(p,\alpha,\bar\alpha)=0.
$$
Denote
$$ 
a(\xi):=f(\xi,0,1),\qquad b(\xi):=\bar\xi f_x(\xi,0,1)+f_y(\xi,0,1). 
$$
A finite point $\xi\in\mathbb{C}$ is a triple point if and only if
\begin{equation}\label{eq:compute}
 b(\xi)^2=3a(\xi)\overline{b(\xi)},\qquad b(\xi)\ne0.
\end{equation}
Its triple tangent is the line through $\xi$ in direction $b(\xi)$.
\end{proposition}
\begin{proof}
Observe that
$$ g(t):=f(\bar\xi+t\xi,1,t)=a(\xi)t^3+b(\xi)t^2+\overline{b(\xi)}t+\overline{a(\xi)}. $$
Definition of triple point (\ref{triplepointtest}) dictates that $g(t)\propto (t-\omega)^3$ with $|\omega|=1$. 
This is possible only if $b=-3a\omega$, $\bar b=3a\omega^2$, hence \eqref{eq:compute}.

Conversely, \eqref{eq:compute} implies $a\ne0$, $|b|=3|a|$ and $\omega=-b/(3a)=-\bar b/b$. Substitution gives exactly $g(t)\propto (t-\omega)^3$. The identity $\omega=-e^{-2\imag\theta}$ implies that $b$ has direction $\theta$ modulo $\pi$. 
\end{proof}
\begin{example}
For the cardioid, we have $p(1)^3=27/4 p$. We define
$$
f(x,y,z):={\bf p}(1)^3-27yz {\bf p}(0),\qquad {\bf p}(a):=x-y\bar a-za.
$$ 
Then $a(\xi)=(\xi-1)^3$ and $b(\xi)=3(\xi-1)^2(\bar\xi-1)-27\xi$ and the equation for triple points  (\ref{eq:compute}) takes the form
$$
E:\qquad\left(-81 \xi^{3}+81 \xi^{2}+81 \xi -81\right) \overline{\xi}+162 \xi^{3}+405 \xi^{2}+162 \xi=0.
$$ 
The conjugate of this equation reads
$$
\bar E:\qquad  \left(162-81 \xi \right) {\overline{\xi}}^{3}+\left(405+81 \xi \right) {\overline{\xi}}^{2}+\left(162+81 \xi \right) \overline{\xi}-81 \xi=0.
$$ 
Eliminating the dependence on $\bar\xi$ from $E,\bar E$ we obtain
$$
{\rm Res}(E,\bar E,\bar\xi)\propto \xi  \left(\xi^{3}-3 \xi^{2}-6 \xi -1\right) \left(\xi^{2}+\xi +1\right)^{3}.
$$
This is an equation of degree ten in $\xi$ but we must exclude points with $b(\xi)=0$ which are solutions to
$$
{\rm Res}(b,\bar b,\bar\xi)=-243 \left(\xi -1\right) \left(\xi^{3}-3 \xi^{2}-6 \xi -1\right).
$$
The factor $\xi-1$ in the second resultant is extraneous, since $b(1)=-27$. Removing the common cubic factor gives the following candidates for triple points:
$$
\xi \left(\xi^{2}+\xi +1\right)^{3}=0.
$$
There are only 3 distinct solutions:
$$
\xi_1=0,\qquad \xi_2=\frac{-1+\imag\sqrt{3}}{2}, \qquad \xi_3=-\frac{1+\imag\sqrt{3}}{2}.
$$
Direct substitution into $E$ shows that all three
solutions are indeed real triple points. Corollary~\ref{threepointscor} excludes further real triple points.
The corresponding tangent directions are
$$
b(\xi_1)=-3,\qquad b(\xi_2)=-9\imag\sqrt{3},\qquad b(\xi_3)=9\imag\sqrt{3}.
$$
Therefore we can see that the triple tangent at $\xi_1$ is horizontal and triple tangents at $\xi_{2},\xi_3$ are vertical. The point of intersection $\chi$ is, evidently, $\chi=-\frac12$.
\end{example}

\begin{example}
For the deltoid, we have
$$
p=-4(\alpha^3+\bar\alpha^3).
$$
We define
$$
f(x,y,z):=xyz+y^3+z^3.
$$
Then $a(\xi)=1$ and $b(\xi)=\xi$ and the equation
for triple points (\ref{eq:compute}) takes the form
$$
E:\qquad \xi^2-3\bar\xi=0.
$$
The conjugate of this equation reads
$$
\bar E:\qquad \bar\xi^2-3\xi=0.
$$
Eliminating the dependence on $\bar\xi$ from
$E,\bar E$ we obtain
$$
{\rm Res}(E,\bar E,\bar\xi)=\xi(\xi^3-27).
$$
We must exclude points with $b(\xi)=0$ which
are solutions to
$$
{\rm Res}(b,\bar b,\bar\xi)=\xi.
$$
Therefore our only candidates for triple points
satisfy
$$
\xi^3-27=0.
$$
There are only 3 distinct solutions:
$$
\xi_1=3,\qquad
\xi_2=\frac{-3+3\imag\sqrt{3}}{2},\qquad
\xi_3=-\frac{3+3\imag\sqrt{3}}{2}.
$$
Direct substitution into $E$ shows that all three
solutions are indeed real triple points.
Corollary~\ref{threepointscor} excludes further
real triple points.
The corresponding tangent directions are
$$
b(\xi_1)=\xi_1,\qquad
b(\xi_2)=\xi_2,\qquad
b(\xi_3)=\xi_3.
$$
Therefore we can see that all three triple tangents
pass through the origin and hence $\chi=0$.
\end{example}

\begin{example}
For the semicubical parabola, we have
$$
27p\cos^2\theta=4\sin^3\theta.
$$
We define
$$
f(x,y,z):=27x(y-z)^2+4(y+z)^3.
$$
Then $a(\xi)=27\xi+4$ and
$b(\xi)=27\bar\xi-54\xi+12$ and the equation
for triple points (\ref{eq:compute}) takes the form
$$
E:\qquad
729\xi^2+1458\xi\bar\xi+729\bar\xi^2
-2592\xi+1296\bar\xi=0.
$$
The conjugate of this equation reads
$$
\bar E:\qquad
729\xi^2+1458\xi\bar\xi+729\bar\xi^2
+1296\xi-2592\bar\xi=0.
$$
Eliminating the dependence on $\bar\xi$ from
$E,\bar E$ we obtain
$$
{\rm Res}(E,\bar E,\bar\xi)
=3570467226624\xi(9\xi-4).
$$
We must exclude points with $b(\xi)=0$ which
are solutions to
$$
{\rm Res}(b,\bar b,\bar\xi)=-243(9\xi-4).
$$
Therefore our only candidate for a finite
triple point satisfies
$$
\xi=0.
$$
Direct substitution into $E$ shows that
$\xi_1=0$ is indeed a real triple point.
The corresponding tangent direction is
$b(\xi_1)=12$, so the triple tangent at
$\xi_1$ is horizontal.

Let us now look for triple points at infinity.
For $\xi=\infty e^{\imag\varphi}$, in the spirit of (\ref{triplepointtestinf}), we compute
$$
f(2\imag t,e^{\imag\varphi},-e^{-\imag\varphi})
=8\imag(27t\cos^2\varphi-4\sin^3\varphi).
$$
This polynomial is at most linear in $t$
and hence cannot have a finite triple root.
However, for $\cos\varphi=0$ it is a nonzero
constant and thus has a triple root at infinity.
Therefore the only triple point at infinity is
$\imag\infty$ and its triple tangent is the
line at infinity itself.

Since the triple point at the origin is a cusp,
the remaining triple point must be repeated, i.e.
$$
\xi_1=0,\qquad
\xi_2=\xi_3=\imag\infty.
$$
The point of intersection of the horizontal
triple tangent at $\xi_1$ with the line at
infinity is, evidently, $\chi=\infty$.
\end{example}

\section*{Acknowledgments}
\subsection*{Funding}
Research supported by GA\v{C}R grant no. 25-18042S and RVO funding for I\v{C}O 67985840.
\subsection*{Data availability}
Data sharing is not applicable to this article as
no datasets were generated or analyzed during
the current study.

\subsection*{Conflict of interest}
The author declares that he has no conflict of interest.

\subsection*{Declaration of generative AI use}
During the preparation of this manuscript, the author
used ChatGPT to assist with language editing and
symbolic computations. The author takes full responsibility for the
final manuscript.

\end{document}